\documentclass[11pt]{amsart}
\usepackage[T1]{fontenc}
\usepackage[utf8]{inputenc}
\usepackage{lmodern}
\usepackage{amsmath,amssymb,amsthm,mathtools}
\usepackage{microtype}
\usepackage[margin=1.05in]{geometry}
\usepackage{hyperref}
\hypersetup{hidelinks}
\allowdisplaybreaks
\newtheorem{theorem}{Theorem}
\newtheorem{proposition}[theorem]{Proposition}
\newtheorem{lemma}[theorem]{Lemma}
\newtheorem{corollary}[theorem]{Corollary}
\theoremstyle{remark}
\newcommand{\M}{\mathcal M}
\newcommand{\N}{\mathcal N}

\newcommand{\R}{\mathbb R}
\newcommand{\C}{\mathbb C}

\newcommand{\supp}{\operatorname{supp}}

\newcommand{\id}{\mathbf 1}
\newcommand{\dd}{\,d}
\newcommand{\ww}{\mathcal W}
\newcommand{\word}{\mathcal A}
\newcommand{\normtwo}[1]{\lVert #1\rVert_{2,\tau}}
\newcommand{\half}{\tfrac12}
\title[Corrected BMV and conditional expectations]{The Corrected BMV Conjecture and Centrality in Finite von Neumann Algebras}
\author{Trung Hoa Dinh}\address{Department of Mathematics and Statistics, Troy University, Troy, AL 36082, USA}\email{thdinh@troy.edu}
\author{Minh Toan Ho}\address{Institute of Mathematics, Vietnam Academy of Science and Technology, 18 Hoang Quoc Viet, Hanoi, Vietnam}\email{hmtoan@math.ac.vn}
\author{Cong Trinh Le}\address{Department of Mathematics and Statistics, Quy Nhon University, 170 An Duong Vuong, Quy Nhon, Gia Lai, Vietnam}\email{lecongtrinh@qnu.edu.vn}
\date{Revised November 27, 2026}
\newcommand{\K}{\mathcal K}
\newcommand{\J}{\mathfrak J}
\newcommand{\D}{\mathsf D}
\newcommand{\sa}{\mathrm{sa}}
\begin{document}
\begin{abstract}
We prove the corrected Bessis--Moussa--Villani conjecture in finite von Neumann algebras with a faithful normal tracial state by constructing a positive planar measure for the second-order trace defect under spectral pinching. The construction uses the scalar Herglotz measures of P\u{a}unescu, R\u{a}dulescu and Thom, an atomic domination estimate and finite-spectrum approximation. For an arbitrary trace-preserving conditional expectation, we obtain a unique compactly supported signed planar measure whose linear projections are positive. We characterize those selfadjoint directions in the target algebra for which the planar measure is positive for every selfadjoint perturbation: precisely the directions central on the complement of the largest central summand on which the expectation is the identity. The necessity of centrality is proved independently of the measure construction through localization of polarized quartic trace moments and Dirichlet averages. We also give bounds on the negative part of the signed measure, characterize equality in the corrected BMV inequalities and obtain an extension to tracial $C^*$-algebras.
\end{abstract}
\maketitle
\begin{center}
\emph{Dedicated to the memory of Professor Jun Tomiyama.}
\end{center}

\section{Introduction}
The Bessis--Moussa--Villani (BMV) conjecture arose from a Laplace-transform problem in quantum statistical mechanics \cite{BMV}. Lieb and Seiringer \cite{LS} established an equivalent polynomial formulation, and Stahl \cite{Stahl} proved the conjecture. Hein\"avaara \cite{Hein} subsequently constructed tracial joint spectral measures for Hermitian matrices, providing a measure-theoretic formulation of symmetrized trace inequalities. P\u{a}unescu, R\u{a}dulescu and Thom \cite{PRT} extended the BMV theorem and the corresponding joint spectral measure construction to finite von Neumann algebras.

The corrected BMV conjecture originates in the failure of an upper bound on symmetrized word traces. Dinh \cite{DinhFailure} proposed a comparison with the spectral pinching of one operator relative to the other. Dinh, Le and Vuong \cite{DLV} proved this corrected inequality for matrices by representing the difference of the traces of two pencils through a positive planar measure. Their one-dimensional loss formula also holds for trace-preserving conditional expectations in finite tracial von Neumann algebras. We establish the positive planar pinching representation for arbitrary finite tracial von Neumann algebras, without assuming hyperfiniteness.

The structural theory of conditional expectations in operator algebras was developed in Tomiyama's series of papers on norm-one projections \cite{Tomiyama,TomiyamaII,TomiyamaIII}. The first paper established the bimodule property of norm-one projections onto operator subalgebras. The subsequent papers studied decompositions associated with central projections, the relation between normality and the $\sigma$-weak closedness of the kernel, and the normal--singular decomposition of bounded linear maps between von Neumann algebras. Tomiyama further investigated product projections in \cite{TomiyamaProduct} and developed the theory of norm-one projections and tensor products in his Copenhagen lectures \cite{TomiyamaLectures}.

The bimodule property is fundamental to the spectral-loss problem considered here. In a finite tracial von Neumann algebra, a trace-preserving conditional expectation $E$ onto a von Neumann subalgebra $\N$ is normal and extends to the orthogonal projection onto $L^2(\N,\tau)$. For each selfadjoint $A\in\N$, it also satisfies $E(xA+yB)=xA+yE(B)$. Trace Jensen inequalities \cite{BrownKosaki,HaradaKosaki} therefore yield a nonnegative trace defect for every scalar convex test function and every real pencil direction $(x,y)$. A stronger property is the existence of a single positive planar measure representing these defects simultaneously. We investigate this property in terms of the center of the range algebra and the kernel of the expectation.

Let $E:\M\to\N$ be the trace-preserving conditional expectation onto a unital von Neumann subalgebra of a finite tracial von Neumann algebra $(\M,\tau)$. For $A=A^*\in\N$ and $B=B^*\in\M$, we construct a unique finite signed measure $\Omega_{E;A,B}$ with compact support such that
\[
\tau f(xA+yB)-\tau f(xA+yEB)
=y^2\int f''(xa+yb)\dd\Omega_{E;A,B}(a,b)
\]
for all real $x,y$ and all $f\in C^2(\R)$. Its total mass is $\normtwo{B-EB}^2/2$, and every linear pushforward is positive. Nevertheless, the measure itself need not be positive. Let $z_E$ be the largest projection in $Z(\M)\cap Z(\N)$ for which $z_E\M=z_E\N$. We prove that positivity for every $B=B^*$ holds exactly when $(1-z_E)A$ belongs to the center of $(1-z_E)\N$. In particular, for a proper inclusion into a finite factor, the permissible directions are exactly the selfadjoint elements of $Z(\N)$.

The construction of the positive pinching measure uses the scalar Herglotz measure of P\u{a}unescu, R\u{a}dulescu and Thom \cite[Proposition 3.2]{PRT}. An atomic domination estimate and a mixed-moment identity give the representation for finite-spectrum operators, and nested spectral approximation yields the general case. The necessity of centrality follows independently from a localization bound for polarized quartic trace moments. A commuting-square decomposition then relates the pinching measures to the signed measures associated with general conditional expectations.

The paper is organized as follows. Section~\ref{sec:prelim} introduces the notation and recalls the scalar Herglotz measure and the trace-sign argument used in its construction. Section~\ref{sec:pinching} establishes atomic domination, constructs the positive planar representation for spectral pinching, and derives the corrected BMV inequalities, their equality conditions, and further consequences. Section~\ref{sec:general} constructs the signed planar measure for general conditional expectations, estimates its negative part, and proves the characterization of centrality through spectral localization. Section~\ref{sec:cstar} extends the pinching representation and the corrected BMV inequalities to tracial $C^*$-algebras via the GNS construction.

\section{Preliminaries}\label{sec:prelim}
We fix the notation for trace-preserving conditional expectations and symmetrized trace words, and recall the scalar measure theorem of P\u{a}unescu, R\u{a}dulescu and Thom. Its holomorphic construction and the associated trace-sign estimate will be used in the proof of atomic domination in Section~\ref{sec:pinching}.

\subsection{Basic notation}
Throughout, $(\M,\tau)$ denotes a finite von Neumann algebra with a faithful normal tracial state, represented on a Hilbert space $\mathcal H$. Write $\M_{\mathrm{sa}}$ and $\M_+$ for its selfadjoint and positive parts. For $X=X^*$ set
\[
I_X=[\min\sigma(X),\max\sigma(X)],\qquad X_+=(X+|X|)/2,\qquad \normtwo X=\tau(X^*X)^{1/2}.
\]
For $A\in\M_{\mathrm{sa}}$, denote by $E_A$ the unique normal, $\tau$-preserving conditional expectation from $\M$ onto the relative commutant
\[
\N_A=\{X\in\M:AX=XA\}.
\]
If $A=\sum_{j=1}^N\alpha_jP_j$ has finite spectrum, $E_A(X)=\sum_jP_jXP_j$. Its $L^2$-extension is the orthogonal projection of $L^2(\M,\tau)$ onto $L^2(\N_A,\tau)$. Set $D=E_A(B)$, $C=B-D$. Then $[A,D]=0$, $E_A(C)=0$ and, for $Y\in\N_A$,
\begin{equation}\label{eq:orthog}
\tau(YC)=0,\qquad \tau(B^2-D^2)=\normtwo C^2\quad(B=B^*).
\end{equation}
For nonnegative integers $n,m$, denote by $\ww_{n,m}$ the words with $n$ letters $A$ and $m$ letters $B$, and define the \emph{normalized word sum}
\[
\word_{n,m}(A,B)=\binom{n+m}{m}^{-1}\sum_{w\in\ww_{n,m}}\tau(w(A,B)).
\]
Thus
\[
\tau((xA+yB)^k)=\sum_{n+m=k}\binom{k}{m}x^ny^m\word_{n,m}(A,B).
\]
For selfadjoint $A$ and $B$, each $\word_{n,m}(A,B)$ is real: taking adjoints reverses every word and leaves the sum unchanged. The corrected BMV statement is
\begin{equation}\label{eq:corrected}
\word_{n,m}(A,B)\ge \tau(A^n E_A(B)^m),\qquad A,B\ge0,\quad n,m\ge0.
\end{equation}

\subsection{Holomorphic spectral selection and the trace sign}\label{subsec:holomorphic}
Write $\C_+=\{z:\operatorname{Im}z>0\}$ and $\C_-=\{z:\operatorname{Im}z<0\}$. For $S,T\in\M_{\mathrm{sa}}$ with $S$ invertible and $z\in\C_+$, put $X(z)=S(z1-T)^{-1}$. For real $r\ne0$,
\[
X(z)-r1=(S-r(z1-T))(z1-T)^{-1}.
\]
The imaginary part of the first factor equals $-r(\operatorname{Im}z)1$. Consequently, both this factor and its adjoint are bounded below; their ranges are closed and dense, so the factor is invertible. As $X(z)$ is invertible, $\sigma(X(z))\cap\R=\varnothing$. A local contour $\Gamma_-$ enclosing its lower spectral component defines
\[
Q_-(z)=\frac1{2\pi i}\oint_{\Gamma_-}(w1-X(z))^{-1}\dd w,
\qquad h_{S,T}(z)=\tau(X(z)Q_-(z)).
\]
Independence of the contour in the holomorphic functional calculus makes the local definitions consistent, and hence $Q_-$ and $h_{S,T}$ are holomorphic on $\C_+$.

We recall the trace-sign argument from \cite[Lemma 3.1]{PRT}. If $L\in P\M P$ has $\sigma(L)\subset\C_-$, then the contour formula implies $\|e^{-itL}\|\le Ke^{-ct}$ for $t\ge0$. Define
\[
V=\int_0^\infty e^{itL^*}e^{-itL}\dd t\in P\M P.
\]
The integral converges in operator norm. Moreover, $V\ge c_0P$ for some $c_0>0$, so $V$ is invertible in $P\M P$. Differentiation yields
\[
iL^*V-iVL=-P,\qquad \operatorname{Im}(VL)=-\half P.
\]
Consequently $Z=V^{1/2}LV^{-1/2}$ satisfies
\begin{equation}\label{eq:sign}
\operatorname{Im}Z=-\half V^{-1},\qquad
-\operatorname{Im}\tau(L)=\half\tau(V^{-1})\ge0.
\end{equation}
For $P\ne0$, faithfulness of $\tau$ makes the inequality strict. If $Q$ is a Riesz idempotent commuting with $X$, its range has an orthogonal projection $P\in\M$, and relative to $P\oplus(1-P)$,
\[
Q=\begin{pmatrix}P&K\\0&0\end{pmatrix},\qquad
X=\begin{pmatrix}L&H\\0&R\end{pmatrix},\qquad
XQ=\begin{pmatrix}L&LK\\0&0\end{pmatrix}.
\]
The Riesz decomposition theorem identifies the spectrum of $L$ with the spectral component selected by $Q$; the spectrum is computed in the corner $P\M P$. Traciality gives $\tau(XQ)=\tau(L)$, so $\operatorname{Im}h_{S,T}(z)\le0$.

The following scalar-measure theorem is due to P\u{a}unescu, R\u{a}dulescu and Thom \cite[Proposition 3.2]{PRT}.
\begin{proposition}\label{prop:scalar}
For $S,T\in\M_{\mathrm{sa}}$ there exists a unique finite positive Borel measure $\nu_{S,T}$ supported in $I_T$ such that, for $x>\max\sigma(T)$,
\begin{equation}\label{eq:scalar}
\int\frac{\dd\nu_{S,T}(a)}{x-a}
=\tau\!\left(\left[(x1-T)^{-1/2}S(x1-T)^{-1/2}\right]_+\right).
\end{equation}
Its mass is $\tau(S_+)$, and $(S,T)\mapsto\nu_{S,T}$ is weakly continuous under operator-norm convergence. For invertible $S$ its Cauchy transform is $h_{S,T}$.
\end{proposition}
\begin{proof}
The full proof is given in \cite[Proposition 3.2]{PRT}. We recall its main steps in our notation. The preceding Lyapunov argument gives $\operatorname{Im}h_{S,T}\le0$, the anti-Herglotz property used in \cite{PRT}. For invertible $S$, $yX(iy)\to-iS$ in norm and the lower Riesz idempotents converge across the spectral gap, giving $yh_{S,T}(iy)\to-i\tau(S_+)$. The asymptotic relation determines the total mass and rules out the linear term in the Herglotz representation. For real $x\notin I_T$, similarity to a selfadjoint congruence identifies the support of the representing measure. The passage to arbitrary selfadjoint $S$ uses norm approximations by invertible selfadjoint operators and weak compactness of finite measures.
\end{proof}

In particular, for sufficiently small $t>0$,
\[
\int\frac{\dd\nu_{S,T}(a)}{1-ta}
=\tau\!\left(\left[(1-tT)^{-1/2}S(1-tT)^{-1/2}\right]_+\right).
\]

\section{Atomic domination and the corrected BMV conjecture}\label{sec:pinching}
The main result of this section is a positive planar representation of the second-order trace defect under spectral pinching in arbitrary finite tracial von Neumann algebras. It yields the corrected BMV inequalities and their equality conditions. The key step is an atomic domination estimate for the scalar Herglotz measure recalled in Section~\ref{sec:prelim}. The estimate compares the mass at an isolated spectral point with the trace of the positive part of the corresponding compression. It gives a positive residual measure for finite-spectrum pinching without any finite-dimensionality assumption on the ambient algebra. We then compute its mixed moments, pass to general selfadjoint operators by nested spectral approximation, and use the coordinate marginals to characterize equality.

\subsection{Atomic domination}
For an isolated point $\lambda$ of $\sigma(T)$, write $P=\id_{\{\lambda\}}(T)$ for its spectral projection. The positive part of a compression to $P\M P$ is taken in that corner.

\begin{lemma}\label{lem:atoms}
Let $S,T\in\M_{\mathrm{sa}}$ and let $\lambda$ be an isolated point of $\sigma(T)$. Then
\begin{equation}\label{eq:atom}
\nu_{S,T}(\{\lambda\})\ge\tau((PSP)_+).
\end{equation}
\end{lemma}
\begin{proof}
When $P=1$, we have $T=\lambda1$, and \eqref{eq:scalar} yields $\nu_{S,T}=\tau(S_+)\delta_\lambda$. We therefore assume $P\ne1$. We first treat the case in which $S$ is invertible and $PSP$ has finite spectrum in $P\M P$.

For $\varepsilon>0$ set
\[
Y_\varepsilon=\varepsilon S((\lambda+i\varepsilon)1-T)^{-1}.
\]
The restriction of $\varepsilon((\lambda+i\varepsilon)1-T)^{-1}$ to $P\mathcal H$ equals $-iP$, while the resolvent on $(1-P)\mathcal H$ is uniformly bounded as $\varepsilon\downarrow0$, since $\lambda$ is isolated in $\sigma(T)$. Hence
\[
Y_\varepsilon\longrightarrow Y_0=-iSP \quad\text{in norm}.
\]
Relative to $P\oplus(1-P)$, $SP$ is lower triangular with diagonal blocks $PSP$ and $0$, so
$\sigma(Y_0)=(-i\sigma_{P\M P}(PSP))\cup\{0\}$. Thus $\sigma(Y_0)$ is finite. Choose disjoint positively oriented contours $\Gamma$ in $\C_-$ enclosing exactly the spectral points $-is$ for $s\in\sigma_{P\M P}(PSP)\cap(0,\infty)$, with no other point of $\sigma(Y_0)$ in their interiors. If this set is empty, take $Q_\varepsilon=0$ throughout. Otherwise, norm convergence of $Y_\varepsilon$ implies that the contours remain in the resolvent set for all sufficiently small $\varepsilon$. Let
\[
Q_\varepsilon=\frac1{2\pi i}\oint_\Gamma(w1-Y_\varepsilon)^{-1}\dd w.
\]
The common-contour resolvent formula gives $Q_\varepsilon\to Q_0$ and $Y_\varepsilon Q_\varepsilon\to Y_0Q_0$ in norm.

For every $\varepsilon>0$, the spectrum of $Y_\varepsilon$ avoids the real axis: it is a nonzero real multiple of $S((\lambda+i\varepsilon)1-T)^{-1}$, and the argument in Subsection~\ref{subsec:holomorphic} applies. Let $E_\varepsilon$ be the Riesz idempotent of $Y_\varepsilon$ selecting its entire spectrum in $\C_-$. The contours defining $Q_\varepsilon$ select a subset of this component. Because the spectral subset enclosed by $\Gamma$ is contained in the lower spectral component of $Y_\varepsilon$, the holomorphic functional calculus gives
\[
E_\varepsilon Q_\varepsilon=Q_\varepsilon E_\varepsilon=Q_\varepsilon.
\]
Thus $R_\varepsilon=E_\varepsilon-Q_\varepsilon$ is an idempotent commuting with $Y_\varepsilon$. The resulting idempotents yield the invariant direct-sum decomposition
\[
\operatorname{ran}E_\varepsilon
=\operatorname{ran}Q_\varepsilon\ \dotplus\ \operatorname{ran}R_\varepsilon.
\]
The Riesz decomposition theorem places the spectrum of the restriction
$Y_\varepsilon|_{\operatorname{ran}R_\varepsilon}$ in $\C_-$. Let
$F_\varepsilon$ be the \emph{orthogonal} projection onto
$\operatorname{ran}R_\varepsilon$; it belongs to $\M$, since it is the range projection of $R_\varepsilon R_\varepsilon^*$.
Relative to $F_\varepsilon\oplus(1-F_\varepsilon)$, the invariance
and the identity $R_\varepsilon|_{\operatorname{ran}R_\varepsilon}=1$
give
\[
Y_\varepsilon=\begin{pmatrix}L_\varepsilon&H_\varepsilon\\0&T_\varepsilon\end{pmatrix},
\qquad
R_\varepsilon=\begin{pmatrix}F_\varepsilon&K_\varepsilon\\0&0\end{pmatrix},
\qquad
Y_\varepsilon R_\varepsilon
=\begin{pmatrix}L_\varepsilon&L_\varepsilon K_\varepsilon\\0&0\end{pmatrix}.
\]
The operator $L_\varepsilon\in F_\varepsilon\M F_\varepsilon$ has spectrum contained in $\C_-$. If $F_\varepsilon=0$, then $R_\varepsilon=0$ and the corresponding trace vanishes. Otherwise the trace-sign identity \eqref{eq:sign} and
traciality yield
\[
-\operatorname{Im}\tau(Y_\varepsilon R_\varepsilon)
=-\operatorname{Im}\tau(L_\varepsilon)
=\tfrac12\tau(V_\varepsilon^{-1})\ge0.
\]
Since $E_\varepsilon=Q_\varepsilon+R_\varepsilon$, it follows that
\[
-\operatorname{Im}\tau(Y_\varepsilon E_\varepsilon)
\ge-\operatorname{Im}\tau(Y_\varepsilon Q_\varepsilon).
\]
The Cauchy transform identity in Proposition \ref{prop:scalar} gives
\[
-\operatorname{Im}\tau(Y_\varepsilon E_\varepsilon)
=\int\frac{\varepsilon^2}{(\lambda-a)^2+\varepsilon^2}\dd\nu_{S,T}(a)
\longrightarrow\nu_{S,T}(\{\lambda\}),
\]
by dominated convergence. Since $Y_0=-iSP$ is lower triangular relative to $P\oplus(1-P)$, the diagonal blocks of $Q_0$ are $\id_{(0,\infty)}(PSP)$ and $0$. Hence the corresponding diagonal blocks of $Y_0Q_0$ are $-i(PSP)_+$ and $0$. By traciality,
\[
-\operatorname{Im}\tau(Y_0Q_0)=\tau((PSP)_+).
\]
Passing to the limit establishes \eqref{eq:atom} for invertible $S$ whose compression $PSP$ has finite spectrum.

For arbitrary selfadjoint $S$, choose invertible selfadjoint operators $S'_j$ converging to $S$ in norm, using bounded Borel functional calculus. In the corner $P\M P$, select finite-spectrum selfadjoint $H_j$ such that
\[
\|H_j-PS'_jP\|<\min\{j^{-1},(2\|(S'_j)^{-1}\|)^{-1}\}.
\]
Set $S_j=S'_j+H_j-PS'_jP$. The perturbation estimate and the Neumann series show that $S_j$ is invertible. Moreover, $PS_jP=H_j$ and $S_j\to S$ in norm. The already-proved case applies to $S_j$. By the weak continuity in Proposition \ref{prop:scalar}, the Portmanteau theorem applied to the closed set $\{\lambda\}$, and norm continuity of $X\mapsto X_+$,
\[
\nu_{S,T}(\{\lambda\})\ge\limsup_j\nu_{S_j,T}(\{\lambda\})
\ge\lim_j\tau((PS_jP)_+)=\tau((PSP)_+).
\]
\end{proof}

\subsection{Positive residual measures and mixed moments}
The atomic domination estimate permits the subtraction of the scalar measure of the pinched pencil while preserving positivity.

For $A,B\in\M_{\sa}$ and $b\in\R$, define the signed residual measure
\[
\rho_b=\nu_{B-b1,A}-\nu_{D-b1,A},\qquad D=E_A(B).
\]
\begin{proposition}\label{prop:residual}
If $A$ has finite spectrum, then $b\mapsto\rho_b$ is a weakly continuous family of positive measures on $I_A$, with $\rho_b=0$ for $b\notin I_B$. For $F\in C(I_A\times I_B)$, the formula
\begin{equation}\label{eq:zeta-disintegration}
\int F(a,b)\dd\zeta(a,b)=\int_{I_B}\left(\int_{I_A}F(a,b)\dd\rho_b(a)\right)\dd b
\end{equation}
defines a finite positive measure supported in $I_A\times I_B$ with total mass $\normtwo{B-D}^2/2$.
\end{proposition}
\begin{proof}
Write $A=\sum_{j=1}^N\alpha_jP_j$ with distinct $\alpha_j$. Since $D$ commutes with $A$, \eqref{eq:scalar} gives
\[
\nu_{D-b1,A}=\sum_j\tau((P_j(B-b1)P_j)_+)\delta_{\alpha_j}.
\]
Lemma \ref{lem:atoms} implies $\nu_{B-b1,A}(\{\alpha_j\})\ge\tau((P_j(B-b1)P_j)_+)$ for every $j$. Since $\nu_{D-b1,A}$ is supported on these finitely many points, $\rho_b\ge0$. Weak continuity follows from Proposition \ref{prop:scalar}. As $E_A$ is unital and positive, $I_D\subset I_B$. For $b>\max\sigma(B)$ both scalar measures vanish. For $b<\min\sigma(B)$, both $B-b1$ and $D-b1$ are positive. Therefore the positive parts in \eqref{eq:scalar} can be omitted, and the resulting Cauchy transforms coincide because $\tau((B-D)F(A))=0$ for every bounded Borel function $F$. Uniqueness of the representing measures gives $\rho_b=0$. Thus $\rho_b=0$ outside $I_B$.

For $F\in C(I_A\times I_B)$, the map $b\mapsto\int F(a,b)\dd\rho_b(a)$ is continuous by weak continuity of $\rho_b$, uniform continuity of $F$, and a uniform bound on $\rho_b(I_A)$. Integration with respect to $b$ therefore defines a bounded positive linear functional on $C(I_A\times I_B)$. Riesz representation gives \eqref{eq:zeta-disintegration} for continuous functions and the monotone-class theorem extends it to bounded Borel functions. If $l=\min\sigma(B)$, $u=\max\sigma(B)$, the layer integral gives
\begin{align*}
\zeta(\R^2)&=\int_l^u\big\{\tau((B-b1)_+)-\tau((D-b1)_+)\big\}\dd b\\
&=\half\tau((B-l1)^2-(D-l1)^2)=\half\normtwo{B-D}^2,
\end{align*}
using \eqref{eq:orthog}. The formula also covers $l=u$.
\end{proof}

We compute the mixed moments of $\zeta$ from the Cauchy transforms of $\nu_{U-b1,A}$. The principal steps are congruence invariance of positive spectral projections and differentiation after integration against a smooth function of the threshold $b$.
We use the following congruence-invariance identity of \cite[Lemma 4.1]{PRT}; we include its proof for completeness.
\begin{lemma}\label{lem:inertia}
If $H=H^*\in\M$ and $K\in\M$ is invertible, then
\[
\tau(\id_{(0,\infty)}(K^*HK))=\tau(\id_{(0,\infty)}(H)).
\]
\end{lemma}
\begin{proof}
If $P,Q$ are projections with $P\wedge Q=0$, then $\tau(P)\le\tau(1-Q)$. Indeed, the polar decomposition of $(1-Q)P$ has initial projection $P$ and final projection dominated by $1-Q$. Let $P_\varepsilon=\id_{[\varepsilon,\infty)}(H)$. The range projection of $K^{-1}P_\varepsilon$ belongs to $\M$ and has trace $\tau(P_\varepsilon)$, by polar decomposition and invertibility of $K$. The quadratic form of $K^*HK$ is strictly positive on each nonzero vector in $K^{-1}P_\varepsilon\mathcal H$. Thus this subspace has trivial intersection with the nonpositive spectral subspace of $K^*HK$. The projection inequality gives
\[
\tau(P_\varepsilon)\le\tau(\id_{(0,\infty)}(K^*HK)).
\]
Normality and $\varepsilon\downarrow0$ give one inequality. Apply the same argument to $K^*HK$ with $K^{-1}$ to obtain the reverse inequality.
\end{proof}

\begin{proposition}\label{prop:mixed}
If $A$ has finite spectrum and $B\ge\delta1$ for some $\delta>0$, the measure $\zeta$ of Proposition~\ref{prop:residual} satisfies, for all integers $p,q\ge0$,
\begin{equation}\label{eq:moments}
\int a^pb^q\dd\zeta(a,b)
=\frac{\word_{p,q+2}(A,B)-\tau(A^pD^{q+2})}{(q+1)(q+2)}.
\end{equation}
\end{proposition}
\begin{proof}
Let $R_t=1-tA>0$ for sufficiently small $t>0$. For any selfadjoint $U$, Proposition \ref{prop:scalar} and the scalar layer-cake identity give
\begin{align}
F_b^U(t)
&:=\int\frac{\dd\nu_{U-b1,A}(a)}{1-ta}
=\tau\big([R_t^{-1/2}(U-b1)R_t^{-1/2}]_+\big)\notag\\
&=\int_0^\infty\tau\!\left(\id_{(0,\infty)}\big(R_t^{-1/2}(U-b1)R_t^{-1/2}-s1\big)\right)\dd s\notag\\
&=\int_0^\infty\tau\!\left(\id_{(b,\infty)}(U-sR_t)\right)\dd s
=\int_0^\infty\tau\!\left(\id_{(b,\infty)}(U-s1+stA)\right)\dd s.\label{eq:tail}
\end{align}
The passage from the second to the third line uses Lemma \ref{lem:inertia} with the invertible congruence $R_t^{-1/2}$.

Fix $q\ge0$. Choose $g\in C_c^\infty(\R)$ with $g\ge0$, $\operatorname{supp}g\subset(0,\infty)$, and $g(b)=b^q$ on $[\delta/2,\|B\|+1]$. Put $F(v)=\int_{-\infty}^v g(b)\dd b$. The support statement in Proposition \ref{prop:residual} implies
\[
G_q(t):=\int\frac{b^q}{1-ta}\dd\zeta(a,b)
=\int_\R g(b)(F_b^B(t)-F_b^D(t))\dd b.
\]
The left side is analytic in $t$ near $0$, with coefficient $[t^p]G_q(t)=\int a^pb^q\dd\zeta$. By \eqref{eq:tail} and Fubini,
\begin{equation}\label{eq:Gtail}
G_q(t)=\int_0^\infty\{\tau(F(B-s1+stA))-\tau(F(D-s1+stA))\}\dd s\qquad(t>0\text{ small}).
\end{equation}
The two terms before subtraction are nonnegative, since $F\ge0$. Furthermore, $R_t\ge\half1$ implies $U-sR_t\le(\|U\|-s/2)1$. Hence $F(U-sR_t)=0$ for sufficiently large $s$, uniformly for $t$ in a small neighborhood of $0$. Tonelli's theorem applies separately to $U=B$ and $U=D$.

Fix $t_0>0$ so that $1-tA\ge\half1$ for $|t|\le t_0$. Since $F$ vanishes on $(-\infty,\inf\operatorname{supp}g]$ and $\sup\sigma(U-s(1-tA))\le\|U\|-s/2$, there exists $H>0$ such that $F(U-s1+stA)=0$ whenever $s\ge H$, $U\in\{B,D\}$, and $|t|\le t_0$. Increasing $H$ if necessary, the same vanishing holds for $F(U+hA-s1)$ with $|h|$ sufficiently small. For $0\le s\le H$, the spectra of the operators under consideration lie in a fixed compact interval. Choose $F_0\in C_c^\infty(\R)$ agreeing with $F$ on a neighborhood of that interval. In the derivative estimates below, $F$ may therefore be replaced by $F_0$ without changing the corresponding operator functions near the parameter origin. Fourier inversion for $F_0$ and the iterated Duhamel formula give
\[
\left\|\frac{d^p}{dh^p}e^{i\xi(X+hK)}\right\|\le |\xi|^p\|K\|^p,
\quad
\left\|\frac{d^p}{dh^p}F_0(X+hK)\right\|
\le\frac{\|K\|^p}{2\pi}\int_\R|\xi|^p|\widehat F_0(\xi)|\dd\xi.
\]
The ordered-simplex formula yields the displayed constant after accounting for the $p!$ terms arising from differentiation. Since $F_0\in C_c^\infty(\R)$, the Fourier integral on the right is finite for each $p$. For $K=A$ or $K=sA$ with $0\le s\le H$, these estimates are uniform in $s$ and in the perturbation parameter near zero. Consequently, differentiation may be interchanged with Fourier inversion and integration over $[0,H]$. The right-hand side of \eqref{eq:Gtail} is smooth on a neighborhood of $t=0$ and agrees with $G_q(t)$ for all sufficiently small positive $t$. As $G_q$ is analytic near zero, their derivatives at $t=0$ coincide.

Define
\[
\Psi_p(v)=\int_0^\infty s^pF(v-s)\dd s.
\]
For fixed $s$, the $p$th Taylor coefficient of $\tau(F(U-s1+stA))$ is $s^p$ times the corresponding coefficient for $\tau(F(U-s1+hA))$. Integrating over $s$ gives
\begin{equation}\label{eq:psi-coeff}
[t^p]G_q(t)=[h^p]\{\tau(\Psi_p(B+hA))-\tau(\Psi_p(D+hA))\},
\end{equation}
Here $[h^p]$ denotes the coefficient of $h^p$ in the Taylor expansion at $h=0$. Scalar Fubini gives
\[
\Psi_p(v)=\frac1{p+1}\int_{-\infty}^v g(b)(v-b)^{p+1}\dd b.
\]
For $v\in[\delta/2,\|B\|+1]$, the functions $g(b)$ and $b^q\id_{[0,\infty)}(b)$ agree on $[\delta/2,v]$. Their difference on $(-\infty,\delta/2)$ contributes a polynomial $Q_{p+1}(v)$ of degree at most $p+1$. Evaluating the remaining integral by the beta-function identity yields
\begin{equation}\label{eq:psi-poly}
\Psi_p(v)=\frac{p!q!}{(p+q+2)!}v^{p+q+2}+Q_{p+1}(v).
\end{equation}
The spectra of $B+hA$ and $D+hA$ lie in this interval for small $h$, because $B,D\ge\delta1$ and $\|D\|\le\|B\|$. Thus \eqref{eq:psi-poly} applies to these operators by functional calculus.

Consider the coefficient of $h^p$ in $\tau(Q_{p+1}(U+hA))$. Each contributing monomial has total degree $r\le p+1$, contains exactly $p$ factors equal to $A$, and therefore contains at most one factor equal to $U$. Terms containing no factor $U$ cancel upon subtraction. By cyclicity of $\tau$, each term containing exactly one factor $U$ is a scalar multiple of $\tau(A^pU)$. The latter is unchanged when $U=B$ is replaced by $U=D$, by \eqref{eq:orthog}. Thus the $Q_{p+1}$ terms cancel in \eqref{eq:psi-coeff}.

The term of degree $p+q+2$ in \eqref{eq:psi-poly} contributes the normalized symmetrized word sum with $p$ occurrences of $A$ and $q+2$ occurrences of $U$. Hence
\begin{align*}
\int a^pb^q\dd\zeta
&=\frac{p!q!}{(p+q+2)!}\binom{p+q+2}{p}
\big(\word_{p,q+2}(A,B)-\word_{p,q+2}(A,D)\big)\\
&=\frac{\word_{p,q+2}(A,B)-\tau(A^pD^{q+2})}{(q+1)(q+2)},
\end{align*}
using $[A,D]=0$ for the last equality.
\end{proof}

\subsection{Spectral approximation and coordinate marginals}
The following two results allow us to pass from finite spectra to arbitrary selfadjoint operators and to establish strictness of the corrected inequalities.

\begin{lemma}\label{lem:nested}
For $A=A^*\in\M$ there are finite-spectrum $A_k=f_k(A)$ such that $I_{A_k}\subset I_A$, $\|A_k-A\|\to0$, and $\N_{A_{k+1}}\subset\N_{A_k}$. For every $B\in\M$,
\[
\normtwo{E_{A_k}(B)-E_A(B)}\longrightarrow0.
\]
\end{lemma}
\begin{proof}
If $A$ is a scalar multiple of the identity, choose $A_k=A$ for all $k$. Otherwise partition $I_A$ into nested dyadic cells of shrinking diameter, consistently assigning each endpoint to one adjacent cell; choose a distinct representative in each nonempty cell. The corresponding simple Borel functions $f_k$ satisfy $\|f_k(A)-A\|\to0$ and $I_{f_k(A)}\subset I_A$. Every spectral projection of $A_k$ is a sum of spectral projections of $A_{k+1}$; consequently the relative commutants decrease. Since $A_k\to A$ in norm and each $A_k$ is a Borel function of $A$,
\[
\bigcap_k\N_{A_k}=\N_A.
\]
Write $D_k=E_{A_k}(B)$. The expectations are orthogonal projections on $L^2(\M,\tau)$ with nested ranges. For $j\ge k$ their projection identities give
\[
\normtwo{D_k-D_j}^2=\normtwo{D_k}^2-\normtwo{D_j}^2.
\]
Since $\|D_k\|_{2,\tau}^2$ decreases to a finite limit, the projection identity shows that $(D_k)$ is Cauchy in $L^2(\M,\tau)$. Denote its limit by $D_\infty$. Since $\|D_k\|\le\|B\|$, a weak-* convergent subnet has a limit $D_0\in\M$. For each $Y\in\M$, the functional $X\mapsto\tau(Y^*X)$ is normal, and $L^2$ convergence implies $\tau(Y^*D_k)\to\langle D_\infty,Y\rangle_{L^2}$. Thus the weak-* limit $D_0$ represents the vector $D_\infty$. All sufficiently late $D_j$ belong to each fixed weak-* closed $\N_{A_k}$, so $D_0\in\bigcap_k\N_{A_k}=\N_A$. Moreover, for $Y\in\N_A$, $\tau(Y^*(B-D_k))=0$ for all $k$. Passing to the limit gives $\tau(Y^*(B-D_0))=0$ for every $Y\in\N_A$. Since $D_0\in\N_A$, this identifies $D_0$ with the $L^2$-orthogonal projection $E_A(B)$.
\end{proof}

For $A,B\in\M_{\sa}$, let $\gamma_C$ be the scalar joint spectral measure of the commuting selfadjoint operators
\[
L_A(X)=AX,\qquad R_A(X)=XA
\]
on $L^2(\M,\tau)$, evaluated at $C=B-D$. Write $\pi_a,\pi_b$ for the coordinate projections on $\R^2$ and put $\ell_t(u,v)=tu+(1-t)v$ for $0\le t\le1$.

\begin{proposition}\label{prop:marginals}
Let $\zeta$ be a finite positive measure supported in $I_A\times I_B$ satisfying \eqref{eq:moments} for all integers $p,q\ge0$. Its coordinate marginals satisfy
\begin{align}
(\pi_b)_\#\zeta(\dd b)
&=\big\{\tau((B-b1)_+)-\tau((D-b1)_+)\big\}\dd b,\label{eq:bmarginal}\\
(\pi_a)_\#\zeta&=\half\int_0^1(\ell_t)_\#\gamma_C\dd t.\label{eq:amarginal}
\end{align}
Both marginals are absolutely continuous with respect to one-dimensional Lebesgue measure.
\end{proposition}
\begin{proof}
The moment identity with $p=0$ gives $\int f''(b)\dd\zeta=\tau(f(B))-\tau(f(D))$ for every polynomial $f$; the affine terms cancel by trace preservation. The identity extends to $f\in C^2(\R)$ by uniform approximation of $f''$ on $I_B$ and integration twice. To identify the second marginal, use the scalar identity for $v\in I_B=[l,u]$,
\[
f(v)=f(l)+f'(l)(v-l)+\int_l^u f''(b)(v-b)_+\dd b.
\]
The affine contributions cancel because $\tau(B-D)=0$. Every continuous function on $I_B$ is the second derivative there of a $C^2$ function; uniqueness of finite measures proves \eqref{eq:bmarginal}. In particular, the function $b\mapsto\tau((B-b1)_+)-\tau((D-b1)_+)$ is nonnegative almost everywhere.

For $p\ge0$, cyclic counting of words with exactly two $B$'s gives
\[
\word_{p,2}(A,B)=\frac1{p+1}\sum_{j=0}^p\tau(A^jBA^{p-j}B).
\]
To verify the formula, cyclically rotate each word so that a distinguished occurrence of $B$ occupies the first position. Counting the possible numbers $j$ of intervening $A$-factors gives the same multiplicity for every $0\le j\le p$, and normalization yields the factor $1/(p+1)$. Substituting $B=D+C$ eliminates the mixed terms because the factor involving $A$ and $D$ belongs to $\N_A$ and $E_A(C)=0$; the $D$-only term is $\tau(A^pD^2)$. Thus \eqref{eq:moments} with $q=0$ gives
\[
\int a^p\dd\zeta=\frac1{2(p+1)}\sum_{j=0}^p\tau(CA^jCA^{p-j}).
\]
By the joint spectral theorem,
\[
\int u^jv^{p-j}\dd\gamma_C(u,v)=\tau(CA^jCA^{p-j}),
\quad
\int_0^1(tu+(1-t)v)^p\dd t
=\frac1{p+1}\sum_{j=0}^pu^jv^{p-j}.
\]
Since both sides define finite measures supported in $I_A$ and have the same moments, polynomial density in $C(I_A)$ proves \eqref{eq:amarginal}.

To prove absolute continuity, first show $\gamma_C$ gives no mass to the diagonal. Let $\{P_{k,j}\}_j$ be the nested spectral partitions used in Lemma \ref{lem:nested}, and let $V_k$ be the union of cells where $u,v$ lie in the same partition interval. Its joint spectral projection acts as $X\mapsto\sum_jP_{k,j}XP_{k,j}=E_{A_k}(X)$. Therefore
\[
\gamma_C(V_k)=\normtwo{E_{A_k}(C)}^2\longrightarrow\normtwo{E_A(C)}^2=0.
\]
The nested partition convention ensures that $(V_k)$ decreases to the diagonal $\{(u,v):u=v\}$, whence $\gamma_C(\{u=v\})=0$. For $u\ne v$, the pushforward of Lebesgue measure on $[0,1]$ by $t\mapsto tu+(1-t)v$ has the explicit density
\[
\frac{\id_{[\min(u,v),\max(u,v)]}(a)}{|u-v|}\qquad\text{with respect to }\dd a.
\]
Since $\gamma_C$ assigns no mass to the diagonal, Tonelli's theorem and the displayed density show that the measure in \eqref{eq:amarginal} is absolutely continuous with respect to Lebesgue measure. The second marginal is already absolutely continuous by \eqref{eq:bmarginal}.
\end{proof}

\subsection{Positive planar representation and corrected BMV inequalities}
The preceding results now yield the positive representation for arbitrary selfadjoint pairs, including the equality characterization in the corrected BMV inequalities.

\begin{theorem}\label{thm:main}
For every $A,B\in\M_{\mathrm{sa}}$, there exists a unique finite positive compactly supported Borel measure $\zeta_{A,B}$ on $\R^2$ such that for all real $x,y$ and $f\in C^2(\R)$,
\begin{equation}\label{eq:representation}
\tau(f(xA+yB))-\tau(f(xA+yD))
=y^2\int f''(xa+yb)\dd\zeta_{A,B}(a,b).
\end{equation}
Its support lies in $I_A\times I_B$ and
\begin{equation}\label{eq:mass}
\zeta_{A,B}(\R^2)=\half\normtwo{B-D}^2.
\end{equation}
Its mixed moments satisfy \eqref{eq:moments} for all integers $p,q\ge0$.
If $A,B\ge0$, then \eqref{eq:corrected} holds. Equality holds for $m=0,1$; for each $n\ge0$, $m\ge2$, equality holds precisely when $[A,B]=0$.
\end{theorem}
\begin{proof}
First suppose that $A$ has finite spectrum and $B\ge\delta1$ for some $\delta>0$, and take the measure $\zeta$ constructed in Proposition~\ref{prop:residual}. For each integer $k\ge2$, Proposition~\ref{prop:mixed} identifies the coefficients of $x^py^{q+2}$, $p+q+2=k$, in the polynomial
\[
y^2\int k(k-1)(xa+yb)^{k-2}\dd\zeta(a,b)
\]
with the corresponding coefficient of $\tau((xA+yB)^k-(xA+yD)^k)$. The terms of degree zero in $y$ vanish on both sides. The coefficients linear in $y$ also agree, since $\tau(A^{k-1}(B-D))=0$. The trace defect vanishes for affine test functions. Thus \eqref{eq:representation} holds for every polynomial $f$.

For fixed $x,y$, all relevant spectra and the set $\{xa+yb:(a,b)\in\supp\zeta\}$ lie in a common compact interval. Approximate $f''$ uniformly there by polynomials and integrate twice with matching initial value and first derivative. This yields polynomial approximants converging uniformly to $f$ together with their second derivatives. Continuous functional calculus and finiteness of $\zeta$ establish \eqref{eq:representation} for $f\in C^2(\R)$.

If $B$ is arbitrary selfadjoint, choose $c$ so that $B+c1\ge\delta1$. Its expectation is $D+c1$. Apply the result to $(A,B+c1)$ and push the resulting measure forward under $(a,b)\mapsto(a,b-c)$. Replacing the test function by $u\mapsto f(u-yc)$ yields \eqref{eq:representation} for $(A,B)$, with support in $I_A\times I_B$ and unchanged total mass. The residual measure for $(A,B+c1)$ at threshold $b+c$ is exactly the residual measure for $(A,B)$ at threshold $b$. Hence the translated measure agrees with the construction in Proposition~\ref{prop:residual}. Polynomial coefficients then give \eqref{eq:moments} without a sign assumption on $B$.

For general $A,B\in\M_{\sa}$, choose the approximants $A_k$ of Lemma~\ref{lem:nested}, put $D_k=E_{A_k}(B)$, and denote by $\zeta_k$ the measure obtained in the finite-spectrum case for $(A_k,B)$. Their supports lie in the fixed compact rectangle $I_A\times I_B$ and their masses are at most $\normtwo B^2/2$ by orthogonality. Weak compactness of finite measures on the compact rectangle yields a subsequence converging weakly to a positive measure $\zeta$.

Norm convergence of $A_k$ gives convergence of all word traces in $A_k$ and $B$. Likewise, the word traces involving $A_k$ and $D_k$ converge to those involving $A$ and $D$, since $D_k\to D$ in $L^2$ and the factors are uniformly bounded in operator norm. Explicitly, if $\|X_i\|,\|Y_i\|\le K\ge1$, telescoping and $\|XYZ\|_{2,\tau}\le\|X\|\|Y\|_{2,\tau}\|Z\|$ give
\[
|\tau(X_1\cdots X_r)-\tau(Y_1\cdots Y_r)|
\le K^{r-1}\sum_{i=1}^r\normtwo{X_i-Y_i}.
\]
Passing to the limit in \eqref{eq:moments} establishes the moment identity for $\zeta$; the case $p=q=0$ gives \eqref{eq:mass}. The polynomial coefficient argument and $C^2$ approximation then yield \eqref{eq:representation}.

If another compactly supported finite measure satisfies \eqref{eq:representation}, applying the identity to monomials and comparing coefficients shows that its mixed moments agree with those of $\zeta$. Both measures lie in some common compact rectangle; Stone--Weierstrass implies equality. Thus every weakly convergent subsequence has the same limit, and compactness implies weak convergence of the full sequence $(\zeta_k)$. This establishes the representation, support, mass and moment assertions.

It remains to prove the corrected inequalities and their equality conditions. For $A,B\ge0$ the support of $\zeta$ lies in the positive quadrant. Equation \eqref{eq:moments} gives for $m\ge2$ the exact remainder
\begin{equation}\label{eq:remainder}
\word_{n,m}(A,B)-\tau(A^nD^m)=m(m-1)\int a^nb^{m-2}\dd\zeta(a,b)\ge0.
\end{equation}
For $m=0$ or $m=1$, equality follows from \eqref{eq:orthog} and the tracial property. Since $A,D$ commute and are positive, $\tau(A^nD^m)\ge0$; the remainder identity therefore also implies nonnegativity of the ordinary BMV coefficients.

By Proposition~\ref{prop:marginals}, absolute continuity of the coordinate marginals implies that both coordinate axes have $\zeta$-measure zero. If $[A,B]\ne0$, then $C\ne0$ and faithfulness with \eqref{eq:mass} gives $\zeta(\R^2)>0$. For $n\ge0$ and $m\ge2$, the function $a^nb^{m-2}$ is strictly positive on $(0,\infty)^2$, with zero powers interpreted as $1$. Thus the remainder is strictly positive for every $n\ge0$, $m\ge2$. Conversely, $[A,B]=0$ implies $D=B$.
\end{proof}

\subsection{Further consequences}
For the following estimates, assume $A,B\ge0$ and write $\alpha=\min\sigma(A)$ and $\beta=\min\sigma(B)$. Zeroth powers, including at zero, are interpreted as $1$.

\begin{corollary}\label{cor:bound}
For integers $n\ge0$ and $m\ge2$,
\[
\word_{n,m}(A,B)-\tau(A^nD^m)
\ge\half m(m-1)\alpha^n\beta^{m-2}\normtwo{B-D}^2.
\]
The corresponding upper bound is obtained by replacing $\alpha,\beta$ by $\|A\|,\|B\|$.
\end{corollary}
\begin{proof}Bound the integrand in \eqref{eq:remainder} on the support rectangle and use \eqref{eq:mass}.\end{proof}

For positive $A,B$, consider the normalized exponential defect
\[
R(x,y)=\frac{\tau(e^{-xA-yB})-\tau(e^{-xA-yD})}{y^2},\qquad x,y\in\R,\quad y\ne0.
\]

\begin{corollary}\label{cor:cm}
The function $R$ extends to an entire function on $\C^2$ given by
\[
R(x,y)=\int e^{-xa-yb}\dd\zeta(a,b).
\]
On $[0,\infty)^2$ it satisfies $(-1)^{r+s}\partial_x^r\partial_y^sR(x,y)\ge0$ for all integers $r,s\ge0$, and
\[
\half e^{-x\|A\|-y\|B\|}\normtwo{B-D}^2
\le R(x,y)\le
\half e^{-x\alpha-y\beta}\normtwo{B-D}^2.
\]
\end{corollary}
\begin{proof}Apply \eqref{eq:representation} to $f(u)=e^{-u}$. Since $\zeta$ has compact support, the integral defines an entire function of $(x,y)$, and differentiation under the integral is valid to every order. Positivity of $a,b$ on the support yields complete monotonicity; support bounds yield the estimates. The value at $y=0$ is prescribed by the integral.\end{proof}

The positive measure also gives a hierarchy of moment inequalities. Put $M_{p,q}=\int a^pb^q\dd\zeta$. For positive $A,B$, every polynomial $P$ in two commuting real variables satisfies
\[
\int|P|^2\dd\zeta\ge0,\quad
\int a|P|^2\dd\zeta\ge0,\quad
\int b|P|^2\dd\zeta\ge0.
\]
Thus for any finite list of indices $(p_i,q_i)$, the matrices
\[
[M_{p_i+p_j,q_i+q_j}]_{i,j},\quad
[M_{p_i+p_j+1,q_i+q_j}]_{i,j},\quad
[M_{p_i+p_j,q_i+q_j+1}]_{i,j}
\]
are positive semidefinite. Further positive semidefinite localizing matrices follow by multiplying $|P(a,b)|^2$ by any of the nonnegative functions $a-\alpha$, $\|A\|-a$, $b-\beta$, or $\|B\|-b$ on the support rectangle. Cauchy--Schwarz gives, for example,
\[
M_{p+1,q}^2\le M_{p,q}M_{p+2,q},\qquad
M_{p,q+1}^2\le M_{p,q}M_{p,q+2}.
\]

The pinching measure can be related to the tracial joint spectral measures of \cite{PRT}. For $A,B\ge0$, let $\mu_{A,B}$ and $\mu_{A,D}$ be the positive tracial joint spectral measures of \cite[Theorem B]{PRT}. For positive $A,U$ these measures satisfy
\begin{equation}\label{eq:prt}
\int(xa+yb)^k\dd\mu_{A,U}(a,b)=\frac{\tau((xA+yU)^k)}{k(k+1)},\qquad k\ge1.
\end{equation} The coordinate-weighted measures have finite total mass, and the second moment in the second coordinate is finite by \eqref{eq:prt}. Let $K=[0,\|A\|]\times[0,\|B\|]$ and define for $U=B,D$ a finite positive measure $J_{A,U}$ on $K$ by
\[
\int_K F\dd J_{A,U}
=\int\left(\int_0^b(b-s)F(a,s)\dd s\right)\dd\mu_{A,U}(a,b),\quad F\in C(K).
\]
The right side is bounded by $\|F\|_\infty\int b^2\dd\mu_{A,U}/2$, finite by \eqref{eq:prt}. Set $\eta=J_{A,B}-J_{A,D}$ and $r_t(a,b)=(ta,tb)$. Then
\begin{equation}\label{eq:radial}
\eta=\int_0^1t(1-t)(r_t)_\#\zeta\dd t\ge0.
\end{equation}
For $p,q\ge0$, integration in the variable $s$ and the moment formula \eqref{eq:prt} give
\begin{align*}
\int a^ps^q\dd\eta(a,s)
&=\frac{\word_{p,q+2}(A,B)-\tau(A^pD^{q+2})}
{(q+1)(q+2)(p+q+2)(p+q+3)}\\
&=\frac{M_{p,q}}{(p+q+2)(p+q+3)}.
\end{align*}
The right side of \eqref{eq:radial} has exactly these moments, since
\[
\int_0^1t^{p+q+1}(1-t)\dd t
=\frac1{(p+q+2)(p+q+3)}.
\]
Both sides are finite signed measures supported in $K$. Since they have identical moments, density of polynomials in $C(K)$ gives \eqref{eq:radial}. In particular,
\[
\eta(K)=\frac1{12}\normtwo{B-D}^2,
\qquad \eta=0\ \Longleftrightarrow\ [A,B]=0.
\]
Define the finite signed measure $\chi=b^2(\mu_{A,B}-\mu_{A,D})$, extended by zero at the origin. Its moments satisfy
\[
\int a^pb^q\dd\chi=(q+1)(q+2)\int a^pb^q\dd\eta.
\]
Equivalently, $\chi=b^2\partial_b^2\eta$ in the sense of distributions. Both sides are compactly supported distributions of finite order. Pairing against $a^pb^q$ gives equal moments, hence all derivatives of their Fourier transforms at the origin agree. The Fourier transforms are entire (Paley--Wiener theory for compactly supported distributions), so they agree identically, proving equality of distributions. Thus the distributional identity records the relation between $\chi$ and $\eta$, while the measure inequality in \eqref{eq:radial} establishes positivity after the stated integration.

\section{General conditional expectations and centrality}\label{sec:general}
The main result of this section characterizes the directions in the range algebra for which joint spectral positivity holds for every selfadjoint perturbation. These are precisely the directions that are central on the summand where the expectation is nontrivial. We first use a commuting square to obtain a signed planar representation and bound its negative part. We next establish a characterization by quartic trace moments, independently of the measure construction, and finally show that universal positivity implies the required localization bound.
\subsection{Signed planar representations}
In this section $E:\M\to\N$ is a trace-preserving conditional expectation onto a unital von Neumann subalgebra. Write $\K=\ker E$ and $\N_{\sa}=\{X\in\N:X=X^*\}$. Fix $A\in\N_{\sa}$ and let $F=E_A$ be the spectral pinching onto $\{A\}'\cap\M$.

The two expectations commute. Indeed, for $U_t=e^{itA}\in\N$, the bimodule property implies
\[
E(U_t XU_t^*)=U_t E(X)U_t^*.
\]
The mean ergodic theorem on $L^2(\M,\tau)$ identifies $F$ with the projection onto the fixed vectors of this unitary group. Since $E$ commutes with each member of the group, it commutes with $F$. Equivalently, $E$ preserves the fixed subspace and its orthogonal complement. Thus $EF=FE$ is the trace-preserving expectation onto $\N\cap\{A\}'$.

The commuting-square identity permits a comparison of two pinching measures and gives the signed representation for the general expectation.

\begin{theorem}\label{thm:signed}
For every $A\in\N_{\sa}$ and $B\in\M_{\sa}$ there is a unique finite signed compactly supported Borel measure $\Omega_{E;A,B}$ satisfying
\begin{equation}\label{planar}
\tau f(xA+yB)-\tau f(xA+yEB)=y^2\int f''(xa+yb)\dd\Omega_{E;A,B}(a,b)
\end{equation}
for all $x,y\in\R$ and $f\in C^2(\R)$. It is supported in $I_A\times I_B$ and satisfies
\begin{align}
\Omega_{E;A,B}(\R^2)&=\half\normtwo{B-EB}^2,\label{eq:general-mass}\\
\int a^nb^m\dd\Omega_{E;A,B}&=\frac{\word_{n,m+2}(A,B)-\word_{n,m+2}(A,EB)}{(m+1)(m+2)}.\label{moment}
\end{align}
Every linear pushforward of $\Omega_{E;A,B}$ is positive. Its negative part in the Jordan decomposition satisfies
\begin{equation}\label{eq:negative}
\Omega_{E;A,B}^-(\R^2)\le\half\normtwo{EB-FEB}^2.
\end{equation}
In particular, $\Omega_{E;A,B}$ is positive whenever $[A,EB]=0$.
\end{theorem}
\begin{proof}
Put $D=FB$, $G=EB$ and $H=ED=FG$. Both $D$ and $H$ commute with $A$. Restrict $E$ to $\{A\}'\cap\M$; its range is $\N\cap\{A\}'$. For each $b\in\R$, define a finite signed measure on the first coordinate by
\[
\lambda_b(S)=\tau\bigl(1_S(A)((D-b1)_+-(H-b1)_+)\bigr),
\]
where $S$ is Borel. It is positive: $1_S(A)$ belongs to the center of $\{A\}'\cap\M$ and to the range of the restricted expectation. Apply trace Jensen on the corresponding corner. For the positive-part function, this inequality also follows directly from the variational formula $\tau(X_+)=\sup_{0\le Q\le1}\tau(QX)$, since the maximizing spectral projection for $H-b1$ in the corner belongs to the range of $E$. Normality gives countable additivity. The kernel vanishes outside $I_B$ because $D,H$ have spectra in $I_B$ and the restricted expectation preserves the trace against $1_S(A)$. The map $b\mapsto\lambda_b(S)$ is continuous by norm continuity of scalar functional calculus for each fixed operator. Consequently
\[
\dd\Lambda(a,b)=\dd\lambda_b(a)\,\dd b
\]
defines a finite positive measure on $I_A\times I_B$ (equivalently, integrate the positive functionals on continuous functions and apply Riesz representation).

The scalar second-order formula, applied using the joint functional calculus for the commuting pairs $(A,D)$ and $(A,H)$, gives
\[
\tau f(xA+yD)-\tau f(xA+yH)=y^2\int f''(xa+yb)\dd\Lambda(a,b).
\]
In detail, subtract the constant and linear terms in the second variable at the left endpoint of $I_B$. These terms cancel because $E(D)=H$ and $A\in\N$. The remaining integral follows from the definition of $\lambda_b$, first for finite sums of products of continuous functions of the two variables and then by uniform approximation. The pinching theorem applied to $(A,B)$ and $(A,G)$ therefore gives
\begin{equation}\label{eq:decomp}
\Omega_{E;A,B}=\zeta_{A,B}+\Lambda-\zeta_{A,G}.
\end{equation}
This is supported in $I_A\times I_B$ because $I_G\subseteq I_B$. The moment formula follows by coefficient comparison in \eqref{planar}; polynomial density gives uniqueness among finite compactly supported signed measures. The mass identity follows by setting $f(v)=v^2$ and using the orthogonality of $B-EB$ to the range of $E$.

For $y\ne0$, the pushforward under $(a,b)\mapsto xa+yb$ is positive: for every nonnegative continuous test function on a compact interval containing the support and the relevant spectra, choose a convex $C^2$ function with that second derivative on the interval. The trace Jensen inequality for $E$ and the identity $E(xA+yB)=xA+yEB$ imply nonnegativity of the integral. For $y=0$, use weak convergence as $y\to0$; compact support and finite total variation justify this limit. Finally, the negative part of a difference of positive measures is dominated by the measure being subtracted. By \eqref{eq:decomp}, $\Omega^-\le\zeta_{A,G}$. The mass formula in Theorem~\ref{thm:main} proves \eqref{eq:negative}. When $[A,G]=0$, $FG=G$ and the negative part is zero.
\end{proof}

As a consequence,
\[
\|\Omega_{E;A,B}\|_{\mathrm{TV}}\le\half\normtwo{B-EB}^2+\normtwo{EB-FEB}^2.
\]
Thus the failure of positivity is bounded by the squared $L^2$ distance from the retained operator to the relative commutant of $A$.

\subsection{Centrality through spectral localization}
For $H,C,V\in\M_{\sa}$ and an integer $n\ge0$, define
\[
 K_n(H;C,V)=[t^2]\word_{n,4}(H,C+tV).
\]
The coefficient $K_n$ is obtained by replacing two of the four occurrences of the second variable by $C$ and the other two by $V$, and summing over the six choices in each word. All these coefficients are real. For $A\in\N_{\sa}$, say that $A$ satisfies the \emph{quartic localization bound} if for every $o\in\R$, $r>0$, integer $k\geq 0$, $C\in\N_{\sa}$ and $V\in\K_{\sa}$ with
\[
 P=1_{[o-r,o+r]}(A),\qquad V=PVP,
\]
one has
\begin{equation}\label{loc}
 |K_{2k}(A-o1;C,V)|\leq 6\,\|C\|^2\tau(V^2)r^{2k}.
\end{equation}

Let $z_E$ be the supremum of the central projections $z$ of $\N$ satisfying $z\K=0$. The bimodule property $E(N_1 XN_2)=N_1E(X)N_2$ implies that $\K$ is an $\N$-bimodule. The supremum of central projections annihilating $\K$ also annihilates it (take finite joins and then their strong limit). Since $\K$ is selfadjoint, $\K z_E=0$ as well. For $X\in\M$,
\[
 z_EX=z_EE(X)=E(X)z_E=Xz_E.
\]
It follows that $z_E\in Z(\M)\cap Z(\N)$ and $z_E\M=z_E\N$. Conversely, any common central projection on which the inclusion is equality annihilates $\K$.

Central decompositions of norm-one projections already appear in Tomiyama's work \cite{TomiyamaII,TomiyamaIII}. In the present tracial setting, the normal expectation $E$ decomposes over $z_E$ and $1-z_E$. Its restriction to $z_E\M$ is the identity, while the kernel of its restriction to $(1-z_E)\M$ has full central support in $(1-z_E)\N$. The latter summand is precisely where the localization bound detects centrality.

The centrality condition will be characterized by the quartic localization bound \eqref{loc}. We first express symmetrized trace words as Dirichlet averages and derive a uniform estimate for their polarized coefficients. We then find spectral corners on which a noncentral direction violates localization. The last auxiliary lemma computes the four-letter contribution on these corners.

\subsection{Word moments and Dirichlet averages}
The cyclicity of the trace gives, for $m\geq1$,
\begin{equation}\label{cyclic}
 \word_{n,m}(H,T)=\binom{n+m-1}{m-1}^{-1}
 \sum_{k_1+\cdots+k_m=n}\tau(H^{k_1}T\cdots H^{k_m}T).
\end{equation}
Indeed, marking one of the $m$ occurrences of $T$ in each word and rotating to that occurrence counts each cyclic gap tuple $n+m$ times in the marked sum. The ratio of the two counts yields \eqref{cyclic}.

For real nodes $\lambda_1,\ldots,\lambda_m$, denote by $\D_{\lambda_1,\ldots,\lambda_m}$ the law of $\sum_jt_j\lambda_j$ for $(t_1,\ldots,t_m)$ uniformly distributed on the standard simplex. Nodes may repeat. These probability measures satisfy
\[
 \int a^n\,d\D_{\lambda_1,\ldots,\lambda_m}(a)=
 \binom{n+m-1}{m-1}^{-1}\sum_{k_1+\cdots+k_m=n}\prod_j\lambda_j^{k_j}.
\]
This follows by integrating the multinomial expansion and using the elementary simplex integral $\mathbb E\prod_jt_j^{k_j}=(m-1)!\prod_jk_j!/(n+m-1)!$. In particular, if $H=\sum_i\lambda_i P_i$ has finite spectrum, then
\begin{equation}\label{dirichlet}
 \word_{n,m}(H,T)=\sum_{i_1,\ldots,i_m}\tau(P_{i_1}T\cdots P_{i_m}T)
 \int a^n\,d\D_{\lambda_{i_1},\ldots,\lambda_{i_m}}(a).
\end{equation}
The individual trace weights need not be nonnegative; the paths used below have nonnegative weights.

\begin{lemma}\label{est}
For selfadjoint $H,H_0,C,V$ with $\|H\|,\|H_0\|\leq M$ and $n\geq1$,
\begin{align}
 |K_n(H;C,V)|&\leq6M^n\|C\|^2\tau(V^2),\label{globalbound}\\
 |K_n(H;C,V)-K_n(H_0;C,V)|
 &\leq6nM^{n-1}\|H-H_0\|\|C\|^2\tau(V^2).\label{continuity}
\end{align}
The first bound also holds for $n=0$ with $M^0=1$.
\end{lemma}
\begin{proof}
In each of the six terms of the $t^2$ coefficient in \eqref{cyclic}, bound the two $V$ factors in $L^2$ and every other factor in operator norm using tracial H\"older. For the difference, telescope the $n$ copies of $H$ one at a time. The average over compositions introduces no extra factor.
\end{proof}

\subsection{Spectral corners}
\begin{lemma}\label{active}
On the nontrivial summand, where $z_E=0$, every nonzero projection $p\in\N$ satisfies $p\K\ne0$.
\end{lemma}
\begin{proof}
If $p\K=0$, then $upu^*\K=0$ for all unitaries $u\in\N$ by the bimodule property. The supremum of these projections is the central support of $p$ in $\N$. It also annihilates $\K$, contrary to $z_E=0$.
\end{proof}

\begin{lemma}\label{corners}
If $A\in\N_{\sa}$ is not central, there exist two disjoint spectral regions of $A$ separated by a positive distance $d$, whose spectral projections have overlapping central supports in $\N$. For every sufficiently fine finite Borel partition refining these regions, there are cells in the respective regions whose spectral projections contain nonzero Murray--von Neumann equivalent subprojections $p,q\in\N$.
\end{lemma}
\begin{proof}
Some spectral cut $e=1_{(-\infty,t]}(A)$ is not central. Otherwise the spectral resolution of $A$ would be central. The central supports of $e$ and $1-e$ therefore overlap. As $1_{[t+\eta,\infty)}(A)$ increases to $1-e$ when $\eta\downarrow0$, the corresponding central supports have supremum equal to the central support of $1-e$. Choose $\eta>0$ with a nonzero overlap. This gives separated regions with $d=\eta$. Central supports of the cells in a finite refinement have joins equal to the supports of the original regions. At least one pair has overlapping central supports. For two such projections $P,Q$, the space $P\N Q$ is nonzero; polar decomposition of a nonzero element gives equivalent nonzero subprojections $p\leq P$, $q\leq Q$.
\end{proof}

\subsection{The polarized four-letter calculation}
Let $A_0$ be a finite-spectrum selfadjoint element with distinct spectral projections $P,Q$ corresponding to $\alpha,\beta$. Choose subprojections $p\le P$ and $q\le Q$ and a partial isometry $u$ with $u^*u=q$ and $uu^*=p$. Set $C=u+u^*$. Let $R_0$ be a spectral projection of $A_0$ corresponding to $\gamma$, with $R_0=P$ or $R_0$ orthogonal to both $P$ and $Q$.

\begin{lemma}\label{path}
If $V=V^*$ is supported in $P$ when $R_0=P$, or has the form $V=X+X^*$ with $X=pXR_0$ when $R_0\ne P$, then for every integer $n\ge0$ and $o\in\R$,
\begin{equation}\label{pathformula}
 K_n(A_0-o1;C,V)=4\tau(pV^2)\int(a-o)^n\,d\D_{\alpha,\alpha,\beta,\gamma}(a).
\end{equation}
\end{lemma}
\begin{proof}
Apply \eqref{dirichlet} with four letters, and select the coefficient of $t^2$ after replacing $T$ by $C+tV$. The two alternating orders $CVCV$ and $VCVC$ vanish even with the spectral projections inserted: $C$ connects $p$ to $q$, whereas $V$ has no support in $Q$. The four cyclic rotations of the remaining order $CCVV$ have identical contributions. The only potentially nonzero spectral path for this order starts at $P$, passes through $Q$, returns to $P$, and then visits $R_0$ before returning to $P$. Its trace weight is $\tau(pV^2)$. When $R_0=P$, the same assertion holds with the last cell equal to $P$; when $R_0\ne P$, it follows from $V=X+X^*$. The simplex measure is symmetric under permutations of its nodes, and translation of all nodes by $-o$ translates its law. This proves \eqref{pathformula}.
\end{proof}

\subsection{Characterization by quartic localization}
The estimates and the spectral-corner calculation give the following characterization.

\begin{theorem}\label{main}
For $A\in\N_{\sa}$ the following conditions are equivalent:
\begin{enumerate}
\item $(1-z_E)A\in Z((1-z_E)\N)$.
\item $A$ satisfies the quartic localization bound \eqref{loc}.
\end{enumerate}
In fact, if (1) fails, there exist $C\in\N_{\sa}$ with $\|C\|=1$, a nonzero $V\in\K_{\sa}$ confined to a spectral interval $[o-r,o+r]$ of $A$, and $k\geq 1$ for which
\[
 K_{2k}(A-o1;C,V)>6\tau(V^2)r^{2k}.
\]
\end{theorem}
\begin{proof}
If condition (1) holds, all discarded perturbations vanish on $z_E$. We can work on the complementary central summand. There $A$ is central in $\N$, so every $C\in\N$ commutes with the spectral projection $P=1_{[o-r,o+r]}(A)$. All terms defining $K_{2k}$ contain two $V$ factors, and $V=PVP$. Consequently their traces are unchanged if all other factors are compressed to $P$. On this corner $\|(A-o1)P\|\leq r$, and Lemma \ref{est} proves \eqref{loc}. The argument uses the original trace restricted to the corner, not a renormalization.

For the converse, work on the nontrivial summand and suppose $A$ is not central. By Lemma \ref{corners} fix separated regions with distance $d>0$. Write $g=d/2$ and $R=\max(1,\|A\|)$; in particular $0<g\leq R$. Set $\varepsilon=g/(8R)$. Choose an even integer $n=2k\geq2$ so large that
\begin{equation}\label{choosek}
 2\varepsilon^3\left(\frac{2R+3g/4}{2R+g/4}\right)^n\geq 8.
\end{equation}
Next fix a positive mesh parameter $\delta$ with
\begin{equation}\label{choosedelta}
 \delta\leq g/4,\qquad 6n(2R)^{n-1}\delta<(g/4)^n.
\end{equation}
The choices of $n$ and $\delta$ depend only on $d$ and $R$.

Take a finite Borel partition of $[-R,R]$ into cells of diameter at most $\delta$, refining the two separated regions. Choose a representative from each nonempty cell, within $[-R,R]$. The representatives are distinct since the cells are disjoint. Write $A_0$ for the corresponding finite-spectrum approximation, so $\|A-A_0\|\leq\delta$. By Lemma \ref{corners}, choose equivalent subprojections $p,q$ in two cells $P,Q$ with representatives $\alpha,\beta$ satisfying $|\alpha-\beta|\geq d$. Choose $u\in\N$ with $u^*u=q$ and $uu^*=p$, and set $C=u+u^*$. Then $\|C\|=1$.

By Lemma \ref{active}, $p\K\ne0$. Decomposing on the right by the partition projections, choose a cell $R_0$ and a nonzero $X\in p\K R_0$. Let $\gamma$ be its representative. If necessary, interchange $P,Q$ and $p,q$ and replace $X$ by $u^*X$; this preserves the norm of $X$ and membership in $\K$. We may arrange that $|\alpha-\gamma|\leq|\beta-\gamma|$. In particular $R_0\ne Q$ and
\begin{equation}\label{gap}
 \operatorname{dist}(\beta,I)\geq g,\qquad I=\operatorname{conv}\{\alpha,\gamma\}.
\end{equation}
If $R_0=P$, choose a nonzero selfadjoint real or imaginary part of $X$ for $V$. It belongs to $\K$ and is supported in $P$. Relative to $p$ and $P-p$, its lower-right block is zero, hence $\tau(pV^2)\geq\tau(V^2)/2$. If $R_0\ne P$, take $V=X+X^*$; then $\tau(pV^2)=\tau(V^2)/2$. In both cases put $s=\tau(V^2)>0$.

Choose the endpoint $o$ of $I$ farthest from $\beta$, and set $L=|\alpha-\gamma|$ and $r=L+\delta$. Every spectral cell supporting $V$ lies inside $[o-r,o+r]$, so $V$ is confined as required in \eqref{loc}. Notice that $L\leq2R$, $|\beta-o|\geq L+g$, and both $\|A-o1\|$ and $\|A_0-o1\|$ are at most $2R$.

Consider the simplex distribution in \eqref{pathformula}. The event on which the weight of the node $\beta$ is at least $1-\varepsilon$ has probability $\varepsilon^3$. On it, the convex combination differs from $\beta$ by at most $2R\varepsilon=g/4$. Therefore $|a-o|\geq L+3g/4$. Since $n$ is even, Lemma \ref{path} gives
\[
 K_n(A_0-o1;C,V)\geq 2s\varepsilon^3(L+3g/4)^n
 \geq 8s(L+g/4)^n.
\]
For the last inequality use \eqref{choosek} and the fact that $(L+3g/4)/(L+g/4)$ decreases with $L\geq0$. By \eqref{continuity} and \eqref{choosedelta},
\begin{align*}
 K_n(A-o1;C,V)&>8s(L+g/4)^n-s(g/4)^n\\
 &\geq 7s(L+g/4)^n>6s r^n.
\end{align*}
This violates \eqref{loc} and proves the theorem. \end{proof}

\subsection{Classification of positive directions}
Define $\J(E)$ to be the set of $A\in\N_{\sa}$ such that $\Omega_{E;A,B}$ is positive for every $B\in\M_{\sa}$. We now connect positivity of the measures with the trace-polynomial characterization above.

\begin{proposition}\label{positivitylocal}
If $A\in\J(E)$, then $A$ satisfies \eqref{loc}. In fact, for $C,V,o,r,k$ as in that bound,
\begin{equation}\label{sharper}
 0\leq K_{2k}(A-o1;C,V)\leq r^{2k}K_0(1;C,V).
\end{equation}
\end{proposition}
\begin{proof}
For $t\ne0$, let $B_t=C+tV$ and $\Omega_t=\Omega_{E;A,B_t}$. Since $EB_t=C$, apply \eqref{planar} to $B_t$. Translate $A$ by $-o1$ and use $H=A-o1$. By \eqref{cyclic} with two letters, the mixed terms with one $V$ vanish under the trace by the bimodule property and trace preservation. Thus
\[
 \int(a-o)^{2j}\,d\Omega_t=\frac{t^2}{2(2j+1)}
 \sum_{i=0}^{2j}\tau(H^i V H^{2j-i} V).
\]
Since $V=PVP$ and $P$ commutes with $H$, the absolute value of every trace in the sum is at most $r^{2j}\tau(V^2)$. Positivity and the bound for all $j$ show that $|a-o|\leq r$ almost everywhere: any mass outside $r+\eta$ would contradict the bound as $j\to\infty$. Therefore
\[
 0\leq\int(a-o)^{2k}b^2\,d\Omega_t\leq r^{2k}\int b^2\,d\Omega_t.
\]
Using \eqref{moment}, multiply by $12$, divide by $t^2$, and let $t\to0$. The constant term of the trace difference is zero and its linear term vanishes because $E(V)=0$. The resulting inequality is \eqref{sharper}. By Lemma \ref{est}, $K_0(1;C,V)\leq6\|C\|^2\tau(V^2)$, proving the localization bound.
\end{proof}

\begin{theorem}\label{classification}
For $A\in\N_{\sa}$, the following conditions are equivalent:
\begin{enumerate}
\item $(1-z_E)A\in Z((1-z_E)\N)$.
\item $\Omega_{E;A,B}$ is positive for every $B\in\M_{\sa}$.
\item The quartic localization bound \eqref{loc} holds.
\end{enumerate}
In particular,
\[
\J(E)=z_E\N_{\sa}\oplus(1-z_E)Z(\N)_{\sa}.
\]
\end{theorem}
\begin{proof}
The equivalence of (1) and (3) is Theorem~\ref{main}; the implication from (2) to (3) is Proposition~\ref{positivitylocal}. For (1) to (2), use the common central decomposition by $z_E$. On $z_E$ the expectation is the identity, so the loss is zero. On $1-z_E$, the direction $A$ commutes with every element of the target algebra, in particular with $EB$. Apply Theorem~\ref{thm:signed} there and sum the measures using the restricted traces. If a summand is nonzero, its restricted trace can be normalized and the measure then rescaled by its trace weight. Uniqueness identifies the resulting measure with $\Omega_{E;A,B}$.
\end{proof}

For a proper inclusion in a finite factor one has $z_E=0$, hence $\J(E)=Z(\N)_{\sa}$. If the target $\N$ is itself a factor and $\N\ne\M$, the conclusion is $\J(E)=\R1$, regardless of whether $\M$ is a factor. For a proper unital subalgebra of a matrix algebra, universal joint positivity for every selfadjoint $A$ and $B$ is therefore equivalent to commutativity of the target. Spectral pinching is the canonical positive case because $A$ is central in $\{A\}'\cap\M$.

If centrality fails on the summand $1-z_E$, the proof of Theorem~\ref{main} provides $H=A-o1$, $C,V,n=2k,r$ for which the coefficient of $t^2$ in
\[
\begin{split}
&\word_{n,4}(H,C+tV)-\word_{n,4}(H,C) -r^n\bigl(\word_{0,4}(H,C+tV)-\word_{0,4}(H,C)\bigr)
\end{split}
\]
is strictly positive. The constant and linear terms vanish by $E(V)=0$ and the bimodule property. For sufficiently small nonzero real $t$ the expression is therefore positive, contrary to the confinement inequality that a positive joint measure for $C+tV$ would satisfy. This test uses only moments with two and four occurrences of the second pencil variable and is independent of the existence of a signed planar measure.

\section{The tracial \texorpdfstring{$C^*$}{C*}-algebra case}\label{sec:cstar}
The positive pinching representation and the corrected BMV inequalities extend to unital $C^*$-algebras equipped with a tracial state, which need not be faithful. The GNS construction reduces this case to the finite von Neumann algebra setting of Section~\ref{sec:pinching}. In this formulation the equality condition is expressed in terms of the commutator in the tracial representation.

Let $\mathcal A$ be a unital $C^*$-algebra with a tracial state $\varphi$, not necessarily faithful. Let $(\pi_\varphi,H_\varphi,\Omega_\varphi)$ be its GNS representation and set
\[
\mathcal M_\varphi=\pi_\varphi(\mathcal A)'',\qquad
\widetilde\varphi(X)=\langle X\Omega_\varphi,\Omega_\varphi\rangle.
\]
The state $\widetilde\varphi$ is a faithful normal tracial state on $\mathcal M_\varphi$. Indeed, Kaplansky density and separate ultraweak continuity of multiplication extend traciality from $\pi_\varphi(\mathcal A)$ to $\mathcal M_\varphi$. If $\widetilde\varphi(X^*X)=0$, then for every $c\in\mathcal A$,
\[
\|X\pi_\varphi(c)\Omega_\varphi\|^2
=\widetilde\varphi(X^*X\pi_\varphi(c)\pi_\varphi(c)^*)
\le\|c\|^2\widetilde\varphi(X^*X)=0.
\]
Since the GNS vector is cyclic, $X=0$.

For $A,B\in\mathcal A_{\sa}$, write
\[
a=\pi_\varphi(A),\qquad b=\pi_\varphi(B),\qquad d=E_a(b),
\]
where $E_a$ is the $\widetilde\varphi$-preserving normal conditional expectation onto $\mathcal M_\varphi\cap\{a\}'$. For nonnegative integers $n,m$, define
\[
\word_{n,m}^{\varphi}(A,B)=
\binom{n+m}{m}^{-1}\sum_{w\in\ww_{n,m}}\varphi(w(A,B)).
\]

\begin{theorem}\label{thm:cstar}
For every $A,B\in\mathcal A_{\sa}$, there exists a unique finite positive Borel measure $\zeta_{A,B}^{\varphi}$ supported in $I_A\times I_B$ and satisfying
\[
\varphi(f(xA+yB))-\widetilde\varphi(f(xa+yd))
=y^2\int_{\R^2} f''(xu+yv)\dd\zeta_{A,B}^{\varphi}(u,v)
\]
for all $x,y\in\R$ and $f\in C^2(\R)$. Its mass is
\[
\zeta_{A,B}^{\varphi}(\R^2)
=\frac12\,\widetilde\varphi\bigl((b-d)^2\bigr).
\]
If $A,B\ge0$, then for all integers $n,m\ge0$,
\[
\word_{n,m}^{\varphi}(A,B)\ge\widetilde\varphi(a^nd^m).
\]
Equality holds for $m=0,1$ and, for each $n\ge0$ and $m\ge2$, precisely when $\varphi([A,B]^*[A,B])=0$.
\end{theorem}
\begin{proof}
Apply Theorem~\ref{thm:main} to $a,b\in\mathcal M_\varphi$. Continuous functional calculus gives $\widetilde\varphi(f(xa+yb))=\varphi(f(xA+yB))$. The spectral inclusions $\sigma(a)\subseteq\sigma(A)$ and $\sigma(b)\subseteq\sigma(B)$ yield the stated support. The representation, mass formula and inequalities follow from that theorem. Finally, $[a,b]=\pi_\varphi([A,B])$ and $\|[a,b]\Omega_\varphi\|^2=\varphi([A,B]^*[A,B])$. Faithfulness of $\widetilde\varphi$ gives the equality characterization. When $\varphi$ is faithful on $\mathcal A$, this condition is equivalent to $[A,B]=0$.
\end{proof}

Traciality is essential: the ordinary BMV coefficient inequalities can already fail for nontracial states on $M_2(\C)$. Consider
\[
A=\begin{pmatrix}1&0\\0&0\end{pmatrix},\qquad
B=\frac12\begin{pmatrix}1&1\\1&1\end{pmatrix},\qquad
v=\frac1{\sqrt5}\begin{pmatrix}1\\-2\end{pmatrix},
\]
and set $\psi(X)=\langle Xv,v\rangle$. Both $A$ and $B$ are positive projections, whereas
\[
\frac12(AB+BA)=\begin{pmatrix}\tfrac12&\tfrac14\\\tfrac14&0\end{pmatrix},
\qquad
\psi\!\left(\frac12(AB+BA)\right)=-\frac1{10}.
\]
The coefficient of $xy$ in $\psi((xA+yB)^2)$ is therefore $-1/5$.

The same construction can be carried out in the enveloping von Neumann algebra: the normal tracial extension of $\varphi$ to $\mathcal A^{**}$ has a central support projection $z_\varphi$, and the von Neumann algebra $z_\varphi\mathcal A^{**}$ is canonically isomorphic to $\mathcal M_\varphi$.

\section*{Declaration of AI-assisted research and writing} OpenAI's ChatGPT was used to assist with the literature review,
exploratory and symbolic calculations, the development and
examination of proof strategies, including the atomic domination
and quartic localization arguments, the drafting and organization
of mathematical exposition, and language and \LaTeX{} editing.
The authors have independently reviewed and verified the
mathematical statements, proofs, calculations, and references,
and take full responsibility for the final content of the manuscript.

\end{document}